\documentclass{amsart}

\usepackage{float}                       
\usepackage{amsmath, amsthm, amssymb}      
\usepackage{graphicx}                    
\usepackage{longtable,todonotes}         
\usepackage{tabularx, colortbl}           
\usepackage{caption}                     
\usepackage{mathtools, mathrsfs, cancel}   
\usepackage{stmaryrd}                     
\usepackage[inline]{enumitem}             

\usepackage{etex}                         
\usepackage{etoolbox}                     

\usepackage{fancyhdr}                     
\usepackage{hyperref}                     
\usepackage[capitalize, nameinlink, noabbrev]{cleveref}  

\PassOptionsToPackage{table,dvipsnames,svgnames}{xcolor}
\usepackage{xcolor}                       

\usepackage{tcolorbox}                    
\tcbuselibrary{breakable, skins, theorems}  
\usepackage[final]{pdfpages}              

\usepackage{tikz, tikz-cd, tikz-qtree}      
\usepackage{tkz-euclide}                   
\usetikzlibrary{%
    arrows, backgrounds, decorations, decorations.markings, 
    decorations.pathreplacing, decorations.pathmorphing, external, 
    calc, hobby, intersections, knots, math, matrix, patterns, 
    positioning, through, shapes%
}
\tikzset{>=latex}
\pgfdeclarelayer{background}
\pgfdeclarelayer{foreground}
\pgfsetlayers{background,main,foreground}
\usepackage{svg}
\newtheorem{thm}{Theorem}[section]

\newtheorem{lem}[thm]{Lemma}

\newtheorem{prop}[thm]{Proposition}

\newtheorem{quest}[thm]{Question}

\theoremstyle{definition}

\newtheorem{const}[thm]{Construction}

\usepackage{dsfont}  

\newcommand{\BR}{\mathbb{R}}

\newcommand{\BZ}{\mathbb{Z}}

\DeclareMathOperator{\Aut}{Aut}

\makeatletter
\renewenvironment{proof}[1][\proofname]{%
   \par\pushQED{\qed}\normalfont%
   \topsep6\p@\@plus6\p@\relax%
   \trivlist\item[\hskip\labelsep\bfseries#1\@addpunct{.}]%
   \ignorespaces%
}{%
   \popQED\endtrivlist\@endpefalse%
}
\makeatother

\usepackage{todonotes}

\newcommand{\wt}{\widetilde}

\renewcommand{\epsilon}{\varepsilon}

\title{Transverse graphs and spiraling laminations in graph mapping tori}
\author{Junzhi Huang and Khanh Le}

\date{\today}

\begin{document}

\maketitle

\vspace*{-0.5cm}{\centerline{\small\it In memory of Maxwell Plummer}}

\begin{abstract}
    Given a mapping torus of an irreducible expanding train track map equipped with a suspension semi-flow, we define a notion of an ``induced lamination" on an embedded transverse graph. When the graph is a cross section, the induced lamination recovers the attracting lamination of the first return map. When the graph is not a cross section, we show that the induced lamination is a spiraling lamination, which is a lamination with only closed leaves and non-closed leaves with both ends spiraling into closed leaves. Our main theorems are analogous to results about transverse surfaces in a pseudo-Anosov mapping torus of a closed hyperbolic surface.
\end{abstract}

\section{introduction}

Let $G = F\rtimes_\rho\BZ$ be a free-by-cyclic group, where $F$ is a finitely generated free group and $\rho$ is an element in $\Aut(F)$. Assume that $\rho$ is realized by a self-map $f:\Gamma \to \Gamma$ of a finite graph $\Gamma$. The mapping torus $Z_f$ is defined to be
\[
Z_f = \Gamma\times[0,1]/(x,1)\sim(f(x),0),
\]
and is naturally a 2-complex with the fundamental group isomorphic to $G$. The product flow in $\Gamma\times[0,1]$ to the positive direction in $[0,1]$ descends to a semi-flow (i.e. an $\BR^+$-action) in $Z_f$, denoted by $\phi$.

We are interested in embedded transverse graphs in $Z_f$, when $f$ is an irreducible expanding train track map. Any such graph $\Theta\subset Z_f$ is dual to an element $[\Theta]\in H^1(Z_f;\BZ)\cong H^1(G;\BZ)$ since $Z_f$ is aspherical. In particular, $\Gamma$, included naturally in $Z_f$ as the image of $\Gamma\times\{0\}$, is transverse to $\phi$ and the class $[\Gamma]$ corresponds to the original splitting of $G$. We say $\Theta$ is a \textbf{cross section}, or a \textbf{section} for short, if every forward flowline intersects $\Theta$. By Dowdall--Kapovich--Leininger \cite[Meta--Theorem]{DKL2}, there is a canonical open convex rational polyhedral cone $\mathcal{C}\subset H^1(Z_f;\BR)$ containing $[\Gamma]$ that is the open convex hull of all the rays dual to cross sections of $\phi$. It is shown in \cite{RuthMeadowMacleod2024Thesis} that many integral classes in $\partial\mathcal{C}$ are represented by embedded transverse graphs, which is necessarily not a cross section by Dowdall--Kapovich--Leininger's theorem. Our main goal is to understand the dynamics of transverse graphs, both sections and non-sections, using laminations on the graphs coming from the dynamics of $\phi$.

We summarize the main results of this paper below. For detailed definitions of the terminology, see \Cref{sec:graphs} and \Cref{sec:laminations}. 

There are many ways to define a lamination on a graph. For our purpose, we define a lamination to be a set of proper immersions of $\BR$ such that the lifts to a universal cover induce a closed subset of the space of unordered pairs of points in the boundary.
For any irreducible expanding (weak) train track map $f$, Bestvina--Feighn--Handel \cite{BFHLaminations} construct a canonical attracting lamination $\Lambda(f)$. We use this lamination $\Lambda(f)$ to define an \textbf{induced lamination} $\Lambda_\Theta$ on a transverse graph $\Theta$. Roughly speaking, $\Lambda_\Theta$ sees how $\Theta$ intersects the suspension of $\Lambda(f)$.


First, we show that the definition of induced laminations organizes the attracting laminations of the first return maps of all cross sections. Note that the first return map for an arbitrary cross section is not necessarily a graph map. However, following \cite[Section 7.1]{DKL2}, any cross section can be perturbed to be \textbf{standard} (see \Cref{sec:sections}) so that the first return map is a graph map. Such a perturbation does not change the induced laminations, so we restrict ourselves to standard cross sections only.

\begin{thm}\label{thm:return}
    Let $Z_f$ be the mapping torus of an irreducible expanding train track map $f:\Gamma\to\Gamma$, and let $\Theta$ be a standard cross section in $Z_f$. Then the first return map $g:\Theta\to\Theta$ is an expanding irreducible weak train track map, and $\Lambda_\Theta$ is the attracting lamination of $g$.
\end{thm}

Next, we study the induced lamination on a non-section transverse graph. Informally, we say a lamination on $\Gamma$ is a \textbf{spiraling lamination} if every leaf either is periodic or spirals into periodic loops on both ends. The formal definition is in \Cref{sec:ends} preceding \Cref{prop:spiraling}.

\begin{thm}\label{thm:main}
Let $Z_f$ be the mapping torus of an irreducible expanding train track map $f:\Gamma\to\Gamma$, and let $\Theta$ be an embedded transverse graph in $Z_f$. Let $\mathcal{C}$ be the canonical cone of sections in the sense of \cite{DKL2}. Then the following are equivalent:
\begin{enumerate}
    \item $\Theta$ is not a cross section;
    \item $\Lambda_\Theta$ contains a closed leaf;
    \item $\Lambda_\Theta$ is a spiraling lamination;
    \item $[\Theta]$ lies on the boundary of $\mathcal{C}$.
\end{enumerate}
\end{thm}

\subsection{Connections to pseudo-Anosov flows in 3-manifolds}

The results in this paper are greatly influenced by the study of surfaces transverse to pseudo-Anosov flows in 3-manifolds. Let $M$ be a mapping torus of a pseudo-Anosov homeomorphism of a closed hyperbolic surface. Then there is a natural pseudo-Anosov suspension flow $\psi$ transverse to the fibration. Work of Thurston \cite{thurston1998hyperbolic} and Fried \cite{Fri79} show that there is a canonical open convex rational polyhedral cone $\mathcal{C}_\psi\subseteq H^1(M;\BR)$ that is the open convex hull of all the rays dual to cross sections to $\psi$, and $\mathcal{C}_\psi$ is also the cone containing all the classes that pair positively with all periodic orbits of $\psi$. The cone of cross section in \cite{DKL2} is an analogue of this theory and has a similar description. See also \cite{AKHR,DKL1,DKL3}.
Fried's work also shows that the invariant foliations of the first return maps of cross sections are organized by the stable and unstable foliations of the pseudo-Anosov flow $\psi$, which directly inspires our \Cref{thm:return}.


In \cite{CooperLongReid}, Cooper--Long--Reid shows that for a non-section surface $S$ transverse to $\psi$, the intersection of $S$ and the stable and the unstable foliations of $\psi$ are a pair of \textbf{finite foliations}, which means the geodesic tightenings of the foliations have only finitely many leaves. Furthermore, each foliation has finitely many closed leaves, and all other leaves are spiraling into the closed leaves. Fenley later generalizes this result to general pseudo-Anosov flows \cite{Fenley-TransverseSurface-1999}. Their theorems are the main motivation for \Cref{thm:main}. The definition of the induced lamination on a transverse graph is the counterpart of the induced lamination on a transverse surface obtained by intersecting with the stable/unstable lamination of the pseudo-Anosov flow.

In a hyperbolic 3-manifold, there is a more geometric dichotomy of $\pi_1$-injective surfaces. Fenley's work \cite[Proposition 4.5]{Fenley-TransverseSurface-1999}, together with foundational work on Kleinian surface groups by Thurston \cite{Thurston} and Bonahon \cite{BonahonSurface}, implies that any non-section transverse surface of a pseudo-Anosov flow in a hyperbolic 3-manifold is quasi-Fuchsian. It is natural to ask whether a similar geometric description holds in free-by-cyclic groups:

\begin{quest}
\label{quest:QuasiConvexity-Of-NonSection}
    Assume further that the automorphism $\rho$ is atoroidal, so the associated free-by-cyclic group $G$ is Gromov hyperbolic by \cite{BriHyp2000}. For any non-section embedded transverse graph $\Theta$, is the image of $\pi_1(\Theta)$ quasi-convex in $\pi_1(Z_f)$?
\end{quest}

A recent paper by Fenley, Landry and Taylor \cite{FLT-CannonThurston} shows that in a hyperbolic 3-manifold, the Cannon-Thurston map of a leaf in a foliation transverse to a quasi-geodesic pseudo-Anosov flow is organized by the orbit space of the flow and the induced lamination on the leaf. We hope the introduction of induced laminations in the free-by-cyclic group setting brings a new perspective to the study of geometry of subgroups of free-by-cyclic groups.

\subsection*{Organization} In \Cref{sec:graphs} and \Cref{sec:laminations}, we review some terminology on graph maps and laminations on graphs, and introduce the setup of the paper. The induced lamination for a transverse graph is defined in \Cref{sec:induced-laminations}. In \Cref{sec:sections}, we consider transverse graphs that are sections of the semi-flow, and prove \Cref{thm:return}. In \Cref{sec:ends}, we consider non-sections, analyze the behavior of the leaves in the induced laminations and prove \Cref{thm:main}. We conclude the paper by studying an example from \cite{DKL2} in \Cref{sec:examples}.

\subsection*{Acknowledgment} First and foremost, the authors would like to thank Maxwell Plummer for his mathematical research, exposition, and many enlightening conversations that inspired this paper. In particular, Maxwell's talk during an RTG seminar at Rice inspired Le to ask an early version of \cref{quest:QuasiConvexity-Of-NonSection}. The authors would also like to thank Spencer Dowdall, Christopher Leininger, Jean Pierre Mutanguha and Samuel Taylor for helpful conversations.

Le acknowledges the support of Rice University and Korea Advanced Institute of Science and Technology (KAIST) during the preparation of this work. In particular, Le was supported by the KAIST–KIAS Collaborative Research Group, 2K-GATE and the National Research Foundation of Korea (NRF) grant funded by the Korean government (MSIT) (No. RS-2025-00513595). Part of this work is completed while Huang was in residence at the Simons Laufer Mathematical Sciences Institute in Berkeley, California, during the Spring 2026 semester. Huang acknowledges the support by the National Science Foundation under Grant No. DMS--2424139. Huang is also partially supported by NSF grant DMS--2505915.

\subsection*{LLM-use disclosure} The authors only used LLM to edit the first draft of the paper. This only resulted in a small correction to \cref{lem:finite-below} in the current version of the paper.      

\section{Graph mapping tori and transverse graphs}\label{sec:graphs}
\subsection{Graph maps}\label{sec:graph-maps}
We refer the reader to \cite{DKL1} for a detailed discussion about graphs and maps between graphs.

Let $\Gamma$ be a finite graph without valence-1 vertices and with a linear structure on edges. Let $V\Gamma$ and $E\Gamma$ be the set of vertices and edges of $\Gamma$ respectively. A \textbf{graph map} $f:\Gamma\to\Gamma$ is a map that sends $V\Gamma$ to $V\Gamma$ and is linear on each component of $f^{-1}(e)$ for every $e\in E\Gamma$.

A graph map $f$ is a \textbf{weak train track map} if for any $n>0$, $f^n$ is locally injective on any edge $e$, and $f$ is a \textbf{train track map} if it is moreover a homotopy equivalence. A graph map $f$ is \textbf{irreducible} if after labeling the edges, its transition matrix $A(f)$ is irreducible, i.e. for any pairs of indices $i,j$, there is $n>0$ such that $(A(f)^n)_{ij}>0$. The map $f$ is \textbf{expanding} if the Perron-Frobenius eigenvalue $\lambda$ of $A(f)$ is greater than $1$. When $A(f)$ is irreducible, the condition on the Perron-Frobenius eigenvalue is equivalent to $A(f)$ not being a permutation matrix. If $f$ is both irreducible and expanding, we can use an eigenvector of $A(f)$ with eigenvalue $\lambda$ to associate a linear metric on $\Gamma$ such that $f$ uniformly expands the metric by $\lambda$ on each edge. This metric is called an \textbf{eigenmetric} associated to $f$.

\subsection*{Setup}
From now on, let $f$ be an irreducible expanding train track map, and let $\Gamma$ be equipped with an eigenmetric such that $f$ acts as expansion by $\lambda$. For any immersed (locally injective) path $\alpha$ in $\Gamma$, we use $|\alpha|$ to denote its length under the eigenmetric.



\subsection{The mapping torus $Z_f$}\label{sec:mapping-torus}
Consider the product $\Gamma\times[0,1]$. It has a natural structure of a CW-complex, where the $0$-cells are $V\Gamma\times\{0,1\}$, the $1$-cells are $E\Gamma\times\{0,1\}\cup V\Gamma\times[0,1]$, and the $2$-cells are rectangles of the form $e\times[0,1]$ for $e\in E\Gamma$. The mapping torus $Z_f$ of $f$ is defined as the quotient
\[
\Gamma\times[0,1]/(x,1)\sim(f(x),0).
\]
It inherits a CW-complex structure from $\Gamma\times[0,1]$. For a rectangle $e\times[0,1]$, let $x$ be a coordinate on $e$ with $0\leq x\leq |e|$, and let $y$ be the coordinate on $[0,1]$. We define a metric on it by
\begin{equation}\label{eq:metric}
\mathrm{d}s^2 = \lambda^{2y}\mathrm{d}x^2+\mathrm{d}y^2.
\end{equation}
The metric on the union of rectangles gives a metric on $\Gamma\times[0,1]$ and descends to a metric on $Z_f$, since $f$ expands the eigenmetric on $\Gamma$ by $\lambda$. We will use this metric for $Z_f$ throughout the paper.

\subsection{The semi-flow $\phi$ and transverse graphs}
There is a semi-flow $\phi$ (i.e. an $\BR^+$-action) on $Z_f$ induced by the local flow in the $[0,1]$ direction on $\Gamma\times[0,1]$. Given an open set $U$ of $Z_f$, a map $\nu:U\to\BR$ is \textbf{flow-regular} if for any $x\in U$, and any small interval $I = [0,\varepsilon)$ such that $\phi^t(x)\in U$ for $t\in I$, the map $\nu_*:I\to\BR$ given by $\nu_*(t) = \nu(\phi^t(x))$ has positive derivative. We say an embedded graph $\Theta\subseteq Z_f$ is \textbf{transverse to $\phi$} if
\begin{itemize}
\item $\Theta\cap Z_f^{(1)} \subseteq V\Theta$, and
\item there is an open neighborhood $U$ of $\Theta$ and a flow-regular map $\nu:U\to\BR$ such that $\nu^{-1}(0) = \Theta$.
\end{itemize}
In particular, a transverse graph is locally separating.
We say an embedded transverse graph $\Theta$ is a \textbf{cross section} of $\phi$ if every forward orbit intersects $\Theta$.

\subsection{Dowdall-Kapovich-Leininger's cone of sections}\label{sec:DKL}

Given $G = F\rtimes_\rho\BZ$ and an expanding irreducible train track map $f:\Gamma\to\Gamma$ representing $\rho$, the authors of \cite{DKL2} consider the \textbf{folded mapping torus} $X_f$ with a semi-flow $\psi$, which is obtained from $Z_f$ by folding rectangles halfway. The pairs $(Z_f,\phi)$ and $(X_f,\psi)$ are related in the sense that there is a natural homotopy equivalence $\Pi:Z_f\to X_f$ semi-conjugating $\phi$ and $\psi$ \cite[Theorem 4.7]{DKL2}. Therefore, there is a canonical identification $H^1(Z_f;\BR)\cong H^1(G;\BR)$. The \textbf{Fried cone} $\mathcal{D}\subseteq H^1(G;\BR)$ associated to $(X_f,\psi)$ is defined to be the cone of cohomology classes that are positive on all the closed orbits of $\psi$. It is proven in \cite[Theorem A]{DKL2} that $\mathcal{D}$ is exactly the open convex hull $\mathcal{C}$ of rays through the integral points dual to cross sections of $\psi$, and the cone $\mathcal{C}$ is canonical, i.e. it only depends on $G$ and the map $G\to\BZ$ inducing the splitting $G = F\rtimes_\rho\BZ$.

\begin{lem}\label{lem:Fried-cone}
    The cone $\mathcal{C}$ is the Fried cone associated to $(Z_f,\phi)$. 
\end{lem}

\begin{proof}
    Since $\mathcal{C}$ is the Fried cone of $(X_f,\psi)$, it suffices to show that a conjugacy class of $G$ is represented by a closed orbit of $\phi$ if and only if it is represented by a closed orbit of $\psi$. The latter statement is clear using the map $\Pi:Z_f\to X_f$. Indeed, a closed orbit of $\phi$ is mapped to a closed orbit of $\psi$. On the other hand, note that the map $\Pi$ is a homeomorphism restricted to the fiber $\Gamma\subset Z_f$. It is then possible to pull back a closed orbit of $\psi$ to a closed orbit of $\phi$. 
\end{proof}


\section{Laminations on graphs}\label{sec:laminations}
\subsection{The attracting lamination}\label{sec:attracting-laminations}

The attracting lamination of an irreducible expanding train track map $f$ was first introduced by Bestvina-Feighn-Handel in \cite{BFHLaminations} as a canonical lamination associated to an irreducible element in $\mathrm{Out}(F_n)$. However, the construction works more generally for expanding irreducible weak train track maps. We recall their construction in this generality here.

\begin{const}[Bestvina-Feighn-Handel]
Let $g:\Theta\to\Theta$ be an expanding irreducible weak train track map, with the Perron-Frobenius eigenvalue $\lambda$ of its transition matrix. Let $x$ be any periodic orbit of $g$ that is not in $V\Theta$, and let $n>0$ be the smallest positive integer such that $g^n(x)=x$ and that $g^n$ preserves the orientation at $x$. Take a small open interval $I$ centered at $x$ and contained in the edge containing $x$. Then for any $k\geq 1$, $g^{kn}(I)$ is an immersed (i.e. locally injective) path in $\Theta$ and $I\subsetneq g^{kn}(I)$. Moreover, we have $|g^{kn}(I)| = \lambda^{kn}|I|$. So there exists a unique isometric immersion $L:\BR\to\Theta$ such that $L(0) = x$ and $L(\lambda^{n}y) = g^{n}L(y)$. The immersion $L$ is called an \textbf{eigenline} of $g$. We say two isometric immersions $L_1,L_2:\BR\to\Theta$ are \textbf{equivalent} if any finite subsegment in $L_1$ is a subsegment of $L_2$, and \emph{vice versa}. The \textbf{attracting lamination} $\Lambda(g)$ is defined to be the set of isometric immersions of $\BR$ to $\Theta$ equivalent to $L$. It turns out that $\Lambda(g)$ is well-defined, i.e. independent of the choice of $x$.
\end{const}

Let $\wt{\Theta}$ be the universal cover of $\Theta$, and let $\pi:\wt{\Theta}\to\Theta$ be the covering map. Fix a lift $\wt{g}$ of $g$ to a map $\wt{\Theta}\to\wt{\Theta}$. For any set $A$ of immersions $\BR\to \Theta$, let $\wt A$ be the set of embeddings $\BR\to\wt{\Theta}$ that lift elements in $A$, and let $\partial \wt A$ be the subset of
\[
\partial^2\wt\Theta = \big (\partial\wt\Theta\times\partial\wt\Theta-\Delta \big)\,/\,(x,y)\sim(y,x)
\]
consisting of the pairs of endpoints of elements in $\wt A$. For the attracting lamination $\Lambda(g)$ defined above, $\partial\wt{\Lambda}(g)$ is a closed subset of $(\partial\wt\Theta)^{(2)}$ by the quasi-periodicity of eigenlines \cite[Proposition 1.8]{BFHLaminations}. In a more modern language, $\Lambda(g)$ induces an algebraic lamination on $\pi_1(\Theta)$ (see also the discussion in \cite[Section 3.6]{KLLaminations}).

In general, we define a \textbf{lamination} on a graph $\Theta$ to be a set $A$ of proper immersions of lines such that $\partial\wt{A}$ is a closed subset of $\partial^2 \wt \Theta$. An element of $A$, $\wt{A}$ or $\partial\wt A$ is called a \textbf{leaf}. 

\medskip

Back to our setting, let $\Lambda(f)$ be the attracting lamination of $f$. Every leaf $\ell$ of $\wt\Lambda(f)$ satisfies $\wt{f}(\ell)\in\wt\Lambda(f)$, and there is a unique leaf $\ell'\in\wt\Lambda(f)$ such that $\wt{f}(\ell') = \ell$
, and we denote $\ell'$ by $\wt{f}^{-1}(\ell)$. Indeed, it is not hard to find $\wt{f}^{-1}(\ell)$ when $\ell$ is an eigenline. It is also true for general leaves because they are all approximated by eigenlines.

\subsection{Induced laminations on transverse graphs}
\label{sec:induced-laminations}

Let $\wt Z_f$ be the universal cover of $Z_f$. It is homeomorphic to the following quotient
\[
\cdots\cup_{g_{n-1}}\Big(\wt{\Gamma}_n\times[0,1]\Big)\cup_{g_n}\Big(\wt{\Gamma}_{n+1}\times[0,1]\Big)\cup_{g_{n+1}}\cdots
\]
where each $\wt{\Gamma}_n$ is a copy of $\wt{\Gamma}$, and $g_n:\wt{\Gamma}_n\times\{1\}\to\wt{\Gamma}_{n+1}\times\{0\}$ is given by $g_n(x,1):=(\wt{f}(x),0)$. By slightly abusing the notations, we continue to denote the image of $\wt\Gamma_n\times\{0\}$ in $\wt{Z_f}$ by $\wt{\Gamma}_n$, and denote $\wt{\Gamma}_0$ simply by $\wt{\Gamma}$ as a canonical lift of $\Gamma$.

The semiflow $\varphi$ lifts to a semiflow $\wt{\varphi}=\wt{\varphi}^t$ in $\wt{Z_f}$. We now define a ``2-dimensional lamination" $\wt\Lambda_2$ on $\wt{Z_f}$, whose elements (which we will called leaves as well) are proper embeddings $\BR^2\hookrightarrow\wt{Z_f}$ obtained by gluing the suspensions of the leaves in $\wt\Lambda(f)$ together in $Z_f$. By the previous discussion, for any leaf $\ell \in \wt{\Lambda}(f)$ and any integer $n\in\BZ$, $\wt{f}^n(\ell)$ is a leaf in $\wt{\Lambda}(f)$. In particular, it is a properly embedded path. Let $\ell_n$ be the image of $\wt{f}^n(\ell)$ in $\wt{\Gamma}_n\subseteq Z_f$. We define a properly embedded plane $P_\ell$ in $\wt{Z_f}$ as the subspace
\[
\dots\cup_{g_{n-1}}(\ell_n\times[0,1])\cup_{g_n}(\ell_{n+1}\times[0,1])\cup_{g_{n+1}}\dots.
\]
The union of all $P_\ell$ with $\ell$ taken over all leaves of $\wt{\Lambda}(f)$ is defined to be $\wt\Lambda_2$. Note that by \eqref{eq:metric}, under the lifted metric on $\wt{Z_f}$, each $P_\ell$ is isometric to the hyperbolic plane up to scaling.

Let $\Theta$ be a transverse graph in $Z_f$, and let $\widehat{\Theta}$ be a lift of $\Theta$ to $\wt{Z_f}$. Note that the embedding of $\Theta$ is not necessarily $\pi_1$-injective, so $\widehat{\Theta}$ can be an infinite graph with non-trivial fundamental group. We will reserve the notation $\wt{\Theta}$ to denote the universal cover of $\Theta$. By transversality, for any leaf $P_\ell$ of $\wt\Lambda_2$, the intersection $P_\ell\cap\widehat{\Theta}$ is a collection of properly embedded bi-infinite paths transverse to the flow restricted to $P_\ell$.




These paths project to $\Theta$ as a collection $\gamma_\ell$ of immersed lines in $\Theta$. We define the \textbf{induced lamination} $\Lambda_\Theta$ to be the union of all possible $\gamma_\ell$ for all $\ell$ a leaf of $\wt\Lambda(f)$. The name is justified by the next lemma.



\begin{lem}\label{lem:alg-lamination}
    The induced lamination $\Lambda_\Theta$ is a lamination on $\Theta$. In other words, $\partial \wt{\Lambda_\Theta}$ is closed in $\partial^2\wt{\Theta}$.
\end{lem}

\begin{proof}

    The only thing we need to show is the closedness of $\partial\wt{\Lambda}_\Theta$. Suppose we have a sequence $\{\xi_n,\eta_n\} \in \wt{\Lambda_\Theta}$ with $\xi_n\to\xi$, $\eta_n\to\eta$ and $\eta\neq\xi$. If we let $\wt{\gamma}_n:\mathbb{R} \to \wt\Theta$ be a sequence of geodesics in $\wt\Theta$ realizing $(\xi_n,\eta_n)$ and $\wt{\gamma}:\mathbb{R} \to \wt\Theta$ be the geodesic realizing $(\xi,\eta)$, then the sequence $\wt\gamma_n$ converges to $\gamma$ uniformly on compact subset. Let $q:\wt\Theta \to \widehat\Theta$ be the universal covering map. Since $\wt{\gamma}_n$ realizes a leaf $(\xi_n,\eta_n) \in \wt{\Lambda_\Theta}$, there exists a leaf $P_{\ell_n}$ in $\wt{\Lambda}_2$ such that the intersection of $P_{\ell_n}$ with $\widehat{\Theta}$ lifts to $\wt{\gamma}_n(\mathbb{R})$ for each $n$.

    Let $\gamma_n$ denote $P_{\ell_n}\cap\widehat{\Theta}$. Up to translating by elements in $\pi_1(Z_f)$ and taking a subsequence, we can assume that all $\gamma_n$ contains a fixed point $z\in\wt\Gamma\subseteq\wt{Z_f}$. We take $z$ as a base point for each $\gamma_n$, and the sequence $\gamma_n$ converge to some embedded $\gamma$ on $\widehat{\Theta}$ on compact sets. Then up to taking a subsequence, we can assume that $\ell_n$, each based at $z$, converge to a leaf $\ell\in\wt\Lambda(f)$, since $\Lambda(f)$ is a lamination on $\Theta$. This implies the planes $P_{\ell_n}$, again based at $z$, converge to the plane $P_\ell\subset\wt{\Lambda}_2$ on compact sets. Therefore, we have $\gamma = \wt{\Theta}\cap P_\ell$, and its projection to $\Theta$ is already in the induced lamination $\Lambda_\Theta$. This proves that $\Lambda_\Theta$ is indeed a lamination.
\end{proof}

\section{Cross sections and proof of \Cref{thm:return}}\label{sec:sections}

In this section, we consider the case where $\Theta$ is a transverse cross section and prove \Cref{thm:return}.

Let $g:\Theta\to\Theta$ be the first return map of $\Theta$ induced by the semi-flow $\phi$. Under our assumption, $\bigcup_{n \in \mathbb{N}} f^{-n}(V\Gamma_n)$ is dense in $\Gamma$. Therefore, as in \cite[Section 7.1]{DKL2} we can perturb $\Theta$ such that every vertex of $\Theta$ eventually flows into the vertical edges of $Z_f$ under $\phi$, and this allows us to subdivide $\Theta$ such that $g(V\Theta)\subseteq V\Theta$. We call such a cross section \textbf{standard}. Note that the perturbation can be made small enough so that the support is disjoint from the vertical edges of $Z_f$. Such a perturbation does not change the induced lamination on $\Theta$.

The same exact proof of \cite[Proposition 7.7]{DKL2} applied to $\Theta$ gives the following lemma:

\begin{lem}
    There exists a linear structure on $\Theta$ such that $g$ is an expanding, irreducible weak train track map.
\end{lem}

This proves the first half of \Cref{thm:return}. To prove the second half, we need to show that the induced lamination $\Lambda_\Theta$ is equal to the attracting lamination $\Lambda(g)$.

\begin{lem}\label{lem:sublamination}
    Let $\alpha$ be the intersection of $\widehat\Theta$ with a leaf $P_\ell\subset\wt{\Lambda}_2$, and let $\overline \alpha$ be its projection to $\Theta$. Then $\overline{\alpha}$ is equivalent to an eigenline of $g$.
\end{lem}

\begin{proof}
    Let $L$ be an eigenline of $g$. It suffices to prove that any subsegment of $L$ is a subsegment of $\overline{\alpha}$, and vice versa.

    We first make the following observation: since $\Theta$ is a cross section, there is a uniform $T>0$ such that the flowline starting from any point in $\wt{Z_f}$ hits a translate of $\widehat{\Theta}$ within time $T$. This, together with discreteness of $\widehat{\Theta}$, implies that for any bi-infinite flowline $\gamma$ in $P_\ell$, $\gamma\cap\widehat\Theta$ is a discrete set of points with the distance between adjacent points uniformly bounded from above and away from zero.

    First, let $\overline{s}$ be a segment of $\overline{\alpha}$, and let $s$ be a lift of $\overline{s}$ to $\alpha$. Since the flow is expanding on $P_\ell$, by the observation there exists an edge $\widehat e$ of a translate $\widehat\Theta'$ of $\widehat\Theta$ such that $s$ is contained in the forward flow image of $\widehat e$. Therefore, under the iteration of $g$, $\overline{s}$ appears in the image of $e$, the projection of $\widehat e$ to $\Theta$. Since $g$ is irreducible, $\overline{s}$ is a segment of $L$.

    Conversely, any segment $\overline{s}$ of $L$ appears in $g^n(e)$ for any $e\in E\Theta$ and a large enough $n>0$. Therefore, by the observation again, we can find some translate $\widehat\Theta'$ of $\widehat\Theta$ such that $\alpha':=\widehat\Theta'\cap P_\ell$ is below $\alpha$, and there are $n-1$ components of $P_\ell\cap p^{-1}(\Theta)$ between $\alpha'$ and $\alpha$. Then $\alpha$ contains the $g^n$ image of any edge in $\alpha'$. In particular, $\overline{\alpha}$ contains $\overline{s}$. 

\end{proof}

\begin{proof}[Proof of \Cref{thm:return}]
To finish the proof of \Cref{thm:return}, it suffices to show that the induced lamination $\Lambda_\Theta$ is the same as the attracting lamination $\Lambda(g)$. By \Cref{lem:sublamination} and \Cref{lem:alg-lamination}, $\Lambda_\Theta$ is a sublamination of $\Lambda(g)$. However, $\Lambda(g)$ is the minimal lamination containing a leaf equivalent to an eigenline, by the definition of the equivalent relation and \cite[Proposition 1.8]{BFHLaminations}, so we must have $\Lambda_\Theta = \Lambda(g)$.    
\end{proof}

%
%

\section{Non-sections and spiraling laminations}\label{sec:ends}

In this section, we will focus on the case where $\Theta$ is not a cross section, and study the behavior of leaves in $\Lambda_\Theta$. We first state two preliminary lemmas.

\begin{lem}\label{lem:forward-miss}
    Suppose $\Theta$ is not a cross section for $\phi$. Then there is a constant $T_0$ depending only on $\Theta$, such that for every edge $e$ of $\Theta$, there is a point $x\in e$ such that $\phi^t(x)$ is disjoint from $\Theta$ for any $t>T_0$.
\end{lem}

\begin{proof}
    Since $\Theta$ has only finitely many edges, it suffices to show that for every single edge $e$, such a constant exists. Note that for each $e$, there is a constant $T(e)$ such that $\phi^{[0,T(e)]}(e)$ surjects the whole $Z_f$, by the expansion property of $\phi$. Then there must be a point $z$ in $e$ such that $\phi^t(z)$ stop hitting $\Theta$ after time $T(e)$. Otherwise, it will contradict $\Theta$ being a non-section.
\end{proof}

The next lemma is an easy consequence of the compactness of $\Theta$. Heuristically, the lemma says the `angles' between $\Theta$ and $\phi$-orbits are uniformly bounded away from zero. We recall that $p:\wt{Z_f}\to Z_f$ is the universal covering map.

\begin{lem}\label{lem:bounded-slope}
     There are uniform constants $\epsilon_0,\epsilon_1>0$, depending only on $Z_f$ and $\Theta$, such that if $P_\ell$ is any leaf of $\wt{\Lambda}_2$, $\alpha$ is any component of $p^{-1}(\Theta)\cap P_\ell$, and $b$ is a point in $\alpha$, then any flowline on $P_\ell$ intersecting the $\epsilon_0$-neighborhood of $b$ also intersects $\alpha$ in a point that is $\epsilon_1$-close to $b$ under the path metric on $\alpha$.
\end{lem}

\medskip

Fix a leaf $P_\ell$ of $\wt\Lambda_2$ that intersects $\widehat{\Theta}$, where $\ell$ is a leaf of $\Lambda(f)$ in $\Gamma$. As discussed in \Cref{sec:induced-laminations}, each leaf $P_\ell\subseteq\wt\Lambda_2$ is homeomorphic to $\BR^2$. We choose an $(x,y)$-coordinate on $P_\ell$ such that
$\wt\phi^t(x,y) = (x,y+t)$ and $\Gamma_n\cap P_\ell = \{y = n\}$. The space of flowlines is hence parametrized by their $x$-coordinates. For a point $z\in P_\ell$, we use $x(z)$ and $y(z)$ to denote its $x$- and $y$- coordinates respectively. 

\begin{figure}
    \centering
    \includegraphics[width=0.5\linewidth]{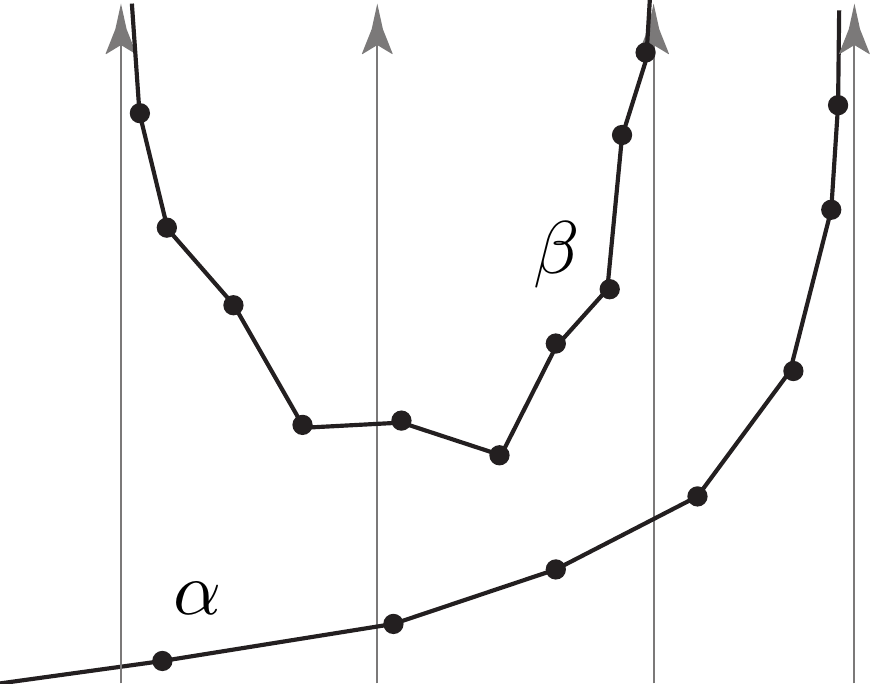}
    \caption{The line $\alpha$ has one vertical end and one horizontal end, while both ends of $\beta$ are vertical. The rightmost vertical ray is an asymptotic ray for the right end of $\alpha$.}
    \label{fig:horizontal-vertical}
\end{figure}

Let $\alpha:\BR\to P_\ell$ be a properly embedded line transverse to $\wt\phi$. In other words, the function $x(\alpha(t))$ is monotone. We will always parametrize $\alpha$ such that $x(\alpha(t))$ is increasing. We call an end of $\alpha$ the \textbf{right end} if there exists a sequence of points converging to it with increasing $x$-coordinates. Note by our choice of parametrization, this is the end where $t\to+\infty$. The other end is called the \textbf{left end} of $\alpha$. In figures we will always draw the right end on the right hand side. We say an end $\mathcal{E}$ of $\alpha$ is \textbf{horizontal} if $|x(\alpha(t))|\to\infty$ as $\alpha(t)\to\mathcal{E}$, and we say $\mathcal{E}$ is \textbf{vertical} if $|x(\alpha(t))|$ stays bounded and $y(\alpha(t))\to+\infty$ as $\alpha(t)\to\mathcal{E}$. See \Cref{fig:horizontal-vertical} for example.

\medskip

For the rest of this section, $\alpha$ will always denote a component of the intersection of $\widehat{\Theta}$ with some leaf $P_\ell\subset\wt{\Lambda}_2$. By our previous discussion, $\alpha$ is a transverse properly embedded line, so the previous discussion applies.

\begin{lem}\label{lem:positive-vertical}
    If an end of $\alpha$ is not horizontal, then it is vertical.
\end{lem}

\begin{proof}
    Suppose the right end of $\alpha$ is non-horizontal, so $\sup x(\alpha(t))$ is a finite real number. If $\liminf_{t\to+\infty}y(\alpha(t))$ is finite or $-\infty$, it contradicts \Cref{lem:bounded-slope}.
\end{proof}

For two points $z_1$ and $z_2$ in $P_\ell$, we say $z_1$ is below $z_2$ if $x(z_1)=x(z_2)$ and $y(z_2)>y(z_1)$. For two subsets $\beta_1$ and $\beta_2$ of $P_\ell$, we say $\beta_1$ is below $\beta_2$ if there are some $z_1$ in $\beta_1$ and $z_2$ in $\beta_2$ such that $z_1$ is below $z_2$.

\begin{lem}\label{lem:finite-below}
    If $\alpha$ has one horizontal end, then there are only finitely many components of $p^{-1}(\Theta)\cap P_\ell$ below $\alpha$. 
\end{lem}

\begin{proof}
    Without loss of generality, assume the left end of $\alpha$ is horizontal. By \Cref{lem:positive-vertical}, it suffices to show for any $z\in\alpha$, there are only finitely many points in $P_\ell$ below $z$ that lie in $p^{-1}(\Theta)\cap P_\ell$. Suppose that is not the case, and $z_1,z_2,\dots$ is an infinite sequence of points in $p^{-1}(\Theta)$ below $z$ with $z_{i+1}$ below $z_i$. Each $z_i$ is contained in a component $\alpha_i$ of $p^{-1}(\Theta)\cap P_\ell$, and the left end of $\alpha_i$ must be horizontal. Let $\alpha_i^-\subseteq\alpha_i$ be the component of $\alpha_i\backslash\{z_i\}$ containing a neighborhood of the left end. Then each flowline starting from a point in $\alpha_i^-$ must intersect $\alpha_j^-$ for $1\leq j<i$. 
    Since $\Theta$ is a finite graph, there is uniform lower bound to the time between consecutive hits at $\Theta$ of every flow line of the semi-flow. Therefore, for any $T>0$, there exists a large $i$ such that any point on $\alpha_i^-$ will hit $\alpha\subseteq p^{-1}(\Theta)$ after time $T$.
    
    Each edge of $p^{-1}(\Theta)$ lies in the interior of a rectangle, so it is either contained in $P$ or disjoint from $P$. Therefore, $\alpha_i^{-1}$ contains a full lift of some edge $e$ of $\Theta$. \Cref{lem:forward-miss} shows that there exists a point on this lift whose flow line misses $p^{-1}(\Theta)$ after time $T_0$. This is the desired contradiction. Therefore, there are only finitely many components of $p^{-1}(\Theta)\cap P_\ell$ below $\alpha$.
\end{proof}


For the next lemma, we introduce the notion of an asymptotic ray and an asymptotic line associated to an vertical end. Let $z_0 = (x_0,y_0)$ be a point in $P_\ell$, and let $r$ be the flow ray from $z_0$, i.e. the half-line $\{x = x_0,y\geq y_0\}$. We say $r$ is an \textbf{asymptotic ray} of $\alpha$ if $r$ is disjoint from $\alpha$, and in any neighborhood of $z_0$, there exists a point whose forward image hits $\alpha$. The point $(x_0,y_0)$ is called the $\textbf{basepoint}$ of $r$. It is clear that $r$ is associated to a unique vertical end of $\alpha$, in the sense that as we move along $\alpha$ to that end, the $x$-coordinates converge to $x_0$. Any two asymptotic rays of $\alpha$ in $P_\ell$ associated to the same end only differ by a compact set. We also say the bi-infinite flowline $\{x = x_0\}$ is an \textbf{asymptotic line} of $\alpha$ associated to that vertical end.

\begin{lem}\label{lem:hv}
    If $\alpha$ has one horizontal end, then the other end is vertical. Moreover, the asymptotic line associated to the vertical end is periodic. In particular, it is disjoint from $p^{-1}(\Theta)$.
\end{lem}


\begin{proof}
    For a point $w$ in $Z_f$ and an integer $n\geq 1$, we define $\epsilon_n(w)$ to be the $n$-th hitting time from $w$ for $\Theta$. That is, if the (open) forward flowline starting from $w$ intersects $\Theta$ no less than $n$ times, then $\epsilon_n(w)$ is the time $t\in(0,+\infty)$ that it hits $\Theta$ for the $n$-th time. Otherwise, define $\epsilon_n(w)$ to be $+\infty$. It is clear that $\epsilon_n$ is continuous away from $\Theta$ if we topologize $(0,+\infty]$ as an interval.

\begin{figure}[h!]
    \centering
    \includegraphics[width=0.75\linewidth]{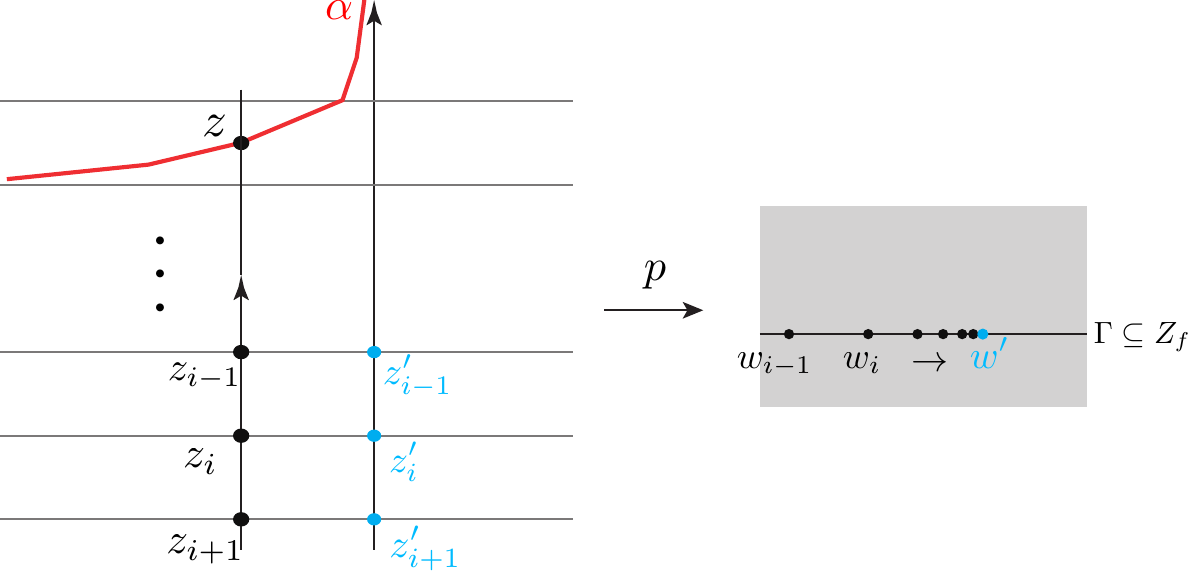}
    \caption{An illustration of the proof of \Cref{lem:hv}.}
    \label{fig:periodic}
\end{figure}

    We refer the reader to \Cref{fig:periodic} for an illustration of the proof we are presenting. Assume the left end of $\alpha$ is horizontal. Take any point $z\in \alpha$, and suppose $z$ has coordinate $(x_0,y_0)$ under the $xy$-coordinate on $P_\ell$. The flowline containing $z$ is the line $\{x = x_0\}$. By \Cref{lem:finite-below}, $\{x=x_0,y\leq y_0\}$ intersects $p^{-1}(\Theta)$ in finitely many point. Let $n$ be the number of points in $\{x=x_0,y\leq y_0\} \cap p^{-1}(\Theta)$. Take a sequence of points $z_1,z_2\dots$ on $\{x=x_0\}$ such that $y(z_i)$ is a sequence of integers going to $-\infty$. Moreover, assume that the flowline starting at each $z_i$ intersects $n-1$ points of $p^{-1}(\Theta)$ before it hits $z$, for some fixed integer $n>0$. In other words, the $n$-th hit happens at $z$. The image $w_i$ of $z_i$ in $Z_f$ lies in $\Gamma$, and $\epsilon_n(w_i)$ goes to $+\infty$. Since $\Gamma$ is compact, up to taking a subsequence, we can assume that $w_i$ converges to a point $w'$. We can also assume that no $w_i$ is a vertex of $\Gamma$, since the flowline $\{x=x_0\}$ is not periodic by \Cref{lem:finite-below}. We can further assume $w_i$ is in the interior of an edge containing $w'$, and $w_i$ approaches $w'$ from one side monotonely. For each $i$, there is a lift $z_i'$ of $w'$ to $P_\ell$ that lies on the same edge as $z_i$.

    For two points $a,b$ on an edge, we use $[a,b]$ to denote the closed interval between them, and similarly for $[a,b)$. If $w'\in\Theta$, then each $z_i'$ is in $p^{-1}(\Theta)$. But $\wt{d}(z_i,z_i')$ limits to zero, and that will contradict \Cref{lem:bounded-slope} since the flowline below $z_1$ is disjoint from $p^{-1}(\Theta)$ . So $w'$ is not in $\Theta$. Up to taking a subsequence, we can assume $[w_i,w']\cap\Theta=\varnothing$ for all $i$, so the function $\epsilon_n$ is continuous on $[w_i,w']$. Since $\epsilon_n(w_i)$ goes to $+\infty$, we have $\epsilon_n(w') = +\infty$. This implies that each $z_i'$ is to the right of $z_i$ since the left end of $\alpha$ is horizontal. Moreover, since we assume $w_i$ approaches $w'$ from one side monotonely, for any $j>i$ the point $w_i$ lifts to a point $\wt{w}_i$ to the left of $z_j$. Since the $n$-th hit of every point in $[\wt{w}_i,z_j]$ happens at $\alpha$, the value of $\epsilon_n$ is finite and continuous for every point in $[w_i,w_j]$. Since this holds for any $j>i$, the value of $\epsilon_n$ is finite for every point in $[w_i,w')$.
    
    Now we know that $w'$ is the first point to the right of $w_i$ with $\epsilon_n(w') = +\infty$, so the flow ray starting from $z_i'$ is an asymptotic ray for $\alpha$. In particular, the right end of $\alpha$ is vertical. Moreover, the $x$-coordinates of $z_i'$ are all equal to the same constant $x'$, $L := \{x = x'\}$ is an asymptotic line for $\alpha$ associated to the right end, and $y(z_i')\to-\infty$ as $i\to+\infty$. Since each $z_i'$ projects to the same point $w'$ in $\Gamma$, $L$ is periodic. This implies $L\cap p^{-1}(\Theta)$ is empty because $\epsilon_n(w') = +\infty$.
    

\end{proof}




We next study more closely the behavior of a vertical end. 
For an asymptotic ray $r$ of $\alpha$, we say $r$ is \textbf{clean} if
\begin{enumerate}
    \item $r\cap p^{-1}(\Theta) = \varnothing$;
    \item the basepoint $z_0$ is contained in $\wt\Gamma_n$ for some $n$, and
    \item there is an edge $e$ of $\wt\Gamma_n$ contained in $P_\ell$, such that the closure of $e$ contains $z_0$, the forward flow image of $e$ intersects $\alpha$ non-trivially, and there are no other asymptotic rays for $\alpha$ based at a point $z_1\neq z_0$ on $e$.
\end{enumerate}
The edge $e$ in (3) is unique for each $r$, and we call it the \textbf{base edge} of $r$. Every asymptotic ray for $\alpha$ has a clean sub-ray since it intersects $o^{-1}(\Theta)$ finitely many times, and any sub-ray of a clean asymptotic ray satisfying (2) is clean. We say a ray $r$ in $\wt{Z_f}$ is \textbf{periodic} if there is a nontrivial element $g\in\pi_1(Z_f)$ such that $g\cdot r \subseteq r$. Any periodic ray projects to an immersed ray in $Z_f$ following a single immersed loop.



\begin{lem}\label{lem:periodic-boundary}
    Let $r$ be a clean asymptotic ray next to $\alpha$. Then up to a compact interval containing the basepoint whose length only depends on $\Theta$, $r$ is periodic.
\end{lem}

\begin{proof}
    Assume that $r$ is associated to the right end of $\alpha$. Then $r$ is to the right of $\alpha$, i.e. if there are two points $(x_1,y)\in\alpha$ and $(x_2,y)\in r$, then $x_1<x_2$. Let $z_0$ be the basepoint of $r$. For simplicity, we write $r(t)=\wt\phi^t(z_0)$ for $t\geq 0$.

    We claim that there is a uniform $N>0$ so that the following statement holds: if $r(t)$ traverses $N$ rectangles in the interior for $0\leq t\leq N$, then $r(t)$ becomes periodic for $t\geq N$. Since a forward flowline contained in the one-skeleton of $\wt{Z_f}$ is periodic, the lemma follows from the claim.

    To prove the claim, let $\varepsilon_0$ be the constant from \Cref{lem:bounded-slope}, let $n$ be a positive integer such that $n\epsilon_0$ is greater than the length of any edge of $\Gamma\subset Z_f$, and let $m$ be the number of rectangles in $Z_f$. Set $N = 3mn$.
    
    Now suppose for $i<t<i+1$, $r(t)$ is in the interior of a rectangle $R_i$ in the cell structure of $\wt{Z_f}$, where $0\leq i \leq {N-1}$. By the choice of $N$, there are two rectangles, $R_{j_1}\neq R_{j_2}$, in the sequence $\{R_i\}$ such that:
    \begin{itemize}
        \item they project to the same rectangle in $Z_f$, or equivalently, there is a group element $g\in\pi_1(Z_f)$ such that $g\cdot R_{j_1} = R_{j_2}$;
        \item $g$ preserves the orientation of the $x$-direction;
        \item $r(j_1)$, the point on $r$ that lies on the bottom side of $R_{j_1}$, and $r(j_2)$, the point on $r$ that lies on the bottom side of $R_{j_2}$, satisfy $\wt{d}(r(j_2),g\cdot r(j_1))<\epsilon_0$, where $\wt{d}$ is the lifted metric on $\wt{Z_f}$ restricted to $P_\ell$.
    \end{itemize}
    For concreteness, let us assume $j_2>j_1$ (see \Cref{fig:contradiction}. The points $g\cdot r(j_1)$ and $r(j_2)$ are both on the bottom side $e_0$ of $R_{j_2}$, and we consider their relative positions.
    
    If $g\cdot r(j_1)$ is on the left of $r(j_2)$, let $r_1$ be the forward flowline starting from $g\cdot r(j_1)$. Since $r$ is clean and $p^{-1}(\Theta)$ is invariant under the $\pi_1(Z_f)$ action, $r_1$ is disjoint from $p^{-1}(\Theta)$. But since $r$ is an asymptotic ray of $\alpha$ for its $+\infty$ end, this means $\alpha\cap e_0$ contains a point $q$ between $g\cdot r(j_1)$ and $r(j_2)$. Since $q$ and $r(j_2)$ are $\epsilon_0$-close, this contradicts our choice of $\epsilon_0$. See also \Cref{fig:contradiction} for an illustration of the contradiction in this case.

    \begin{figure}[h!]
        \centering
        \includegraphics[width=0.4\linewidth]{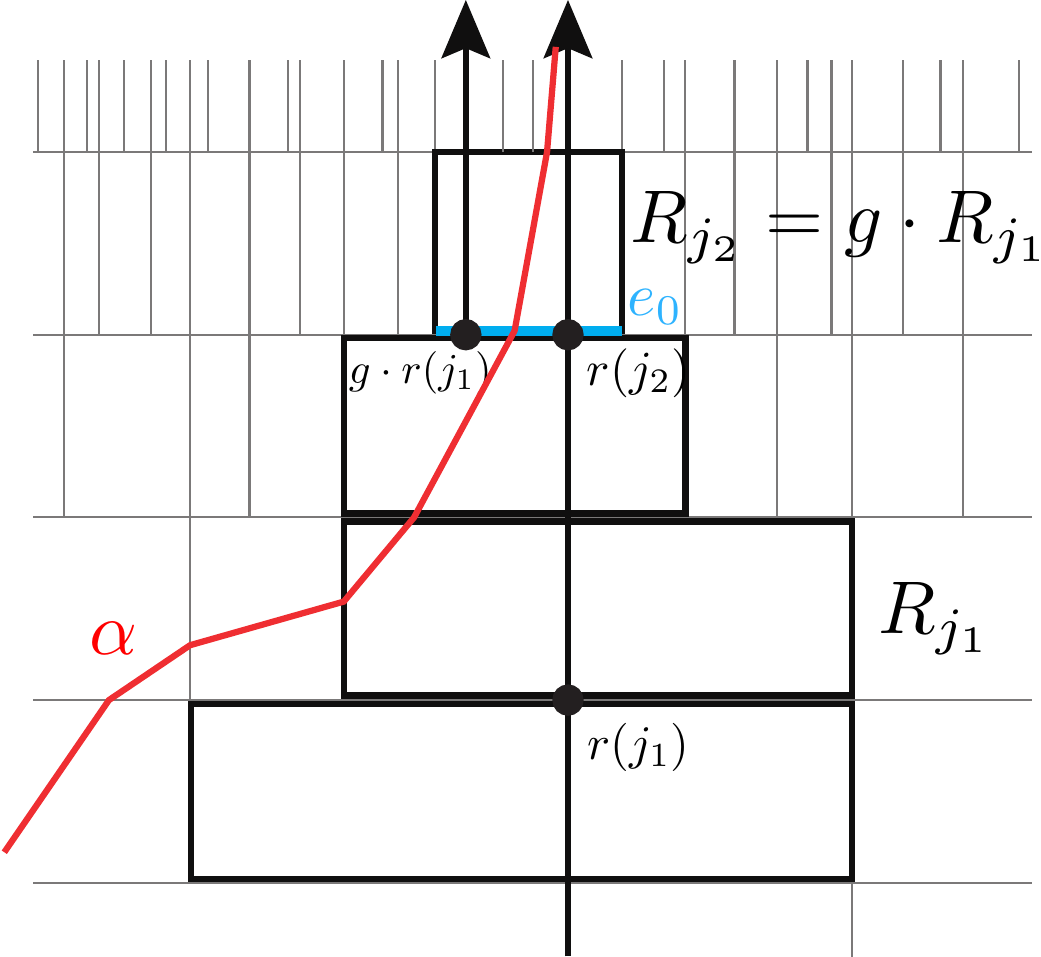}
        \caption{An impossible picture: the points $g\cdot r(j_1)$ and $r(j_2)$ are too close so that it is impossible for $\alpha$ to go between them without hitting the forward flowlines from $r(j_2)$.}
        \label{fig:contradiction}
    \end{figure}

    If $g\cdot r(j_1)$ is on the right of $r(j_2)$, let $r_2$ be the forward flowline starting from $g^{-1}r(j_2)$. By the same reasoning, $r_2$ is disjoint from $p^{-1}(\Theta)$, creating an intersection point of $\alpha$ and the bottom edge of $R_{j_1}$ that is $\epsilon_0$-close to $r(j_1)$. This is again a contradiction.

    Therefore, we must have $g\cdot r(j_1) = r(j_2)$, and $r$ becomes periodic after time $t = j_1\leq N$.
    \end{proof}
    
    Next, we show that if an end of $\alpha$ is vertical, then any ray in $\alpha$ containing a neighborhood of this end has a periodic sub-ray.

    \begin{lem}\label{lem:asymptotic-end}
        Let $r$ be a periodic clean asymptotic ray for $\alpha$, whose existence is assured by \Cref{lem:periodic-boundary}, and let $e$ be the base edge of $r$. Let $H_e\subseteq P_\ell$ be the forward image of $e$. Then $\alpha^\circ = \alpha\cap H_e$ is a periodic ray. Moreover, if $g$ is a nontrivial element in $\pi_1(Z_f)$ sending $r$ into $r$ and preserves the orientation of the $x$-direction, then $g$ also sends $\alpha^\circ$ into $\alpha^\circ$. 
    \end{lem}

    \begin{proof}
        Without loss of generality, suppose $r$ is associated to the right end of $\alpha$. Let $S$ be the set of infinite components $\gamma$ of $p^{-1}(\Theta)\cap H_e$ such that $r$ is an asymptotic ray for the right end of $\gamma$. For any element $\gamma$ of $S$, let $n(\gamma)$ be the number of elements in $S$ between $\gamma$ and $r$. It is clear that $n(\gamma)$ is finite and non-negative, and $n(\gamma_1) = n(\gamma_2)$ if and only if $\gamma_1 =\gamma_2$.
        
        For any element $g\in\pi_1(Z_f)$ that sends $r$ into $r$ and preserves the orientation of the $x$-direction, we have $g(H_e)\subseteq H_e$. There is an induced map $g_*:S\to S$ such that $g_*(\gamma)$ is the unique element in $S$ containing $g(\gamma)$. But $n(g_*(\gamma)) = n(\gamma)$ by the group invariance of $p^{-1}(\Theta)$. This means $g_*(\gamma)\subseteq\gamma$ for all $\gamma$ in $S$, finishing the proof.
    \end{proof} 

    \begin{lem}\label{lem:periodic-line}
        If $\alpha$ has one vertical end and one horizontal end, then $\alpha$ is periodic.
    \end{lem}

    \begin{proof}
        When $\alpha$ has one vertical end and one horizontal end, then there exists an exhausting sequence of clean asymptotic rays for the vertical end of $\alpha$ by the last part of \Cref{lem:hv}. One can then apply \Cref{lem:asymptotic-end} to an exhausting sequence of subrays of $\alpha$ containing the $+\infty$ and conclude that the whole line $\alpha$ is periodic.
    \end{proof}

    For an immersed line $\gamma$ on a graph, we say $\gamma$ is \textbf{closed} if the immersion factors through a covering map $\BR\to \BR/\BZ$, and we say $\gamma$ is \textbf{spiraling} if each end of $\gamma$ has a connected neighborhood $r$ such that the immersion on $r$ factors through the map $\BR_{\geq 0}\hookrightarrow\BR \to \BR/\BZ$. We say a lamination on a graph is a \textbf{spiraling lamination} if each leaf is either closed or spiraling.

    \begin{prop}\label{prop:spiraling}
        Let $\Theta$ be a transverse graph in $Z_f$ that is not a cross section. Then $\Lambda_\Theta$ is a spiraling lamination.
    \end{prop}

    \begin{proof}
        By definition, every leaf of $\Lambda_\Theta$ is covered by a properly embedded line $\alpha\subseteq Z_f$ that arises as  a component of the intersection of $\widehat{\Theta}$ with some 2-dimensional leaf $P_\ell$ in $\wt{\Lambda}_2$. By \Cref{lem:positive-vertical} and \Cref{lem:hv}, either $\alpha$ has two vertical ends, or it has one vertical end and one horizontal end. In the first case, by \Cref{lem:asymptotic-end} $\alpha$ covers a spiraling leaf. In the second case, by \Cref{lem:periodic-line}, $\alpha$ covers a closed leaf. Since the two cases are exhaustive, we conclude that $\Lambda_\Theta$ is a spiraling lamination.
    \end{proof}

We are now ready to prove \Cref{thm:main}.

\begin{proof}[Proof of \Cref{thm:main}]

$(1)\implies (3)$: This is the content of \Cref{prop:spiraling}.

$(3)\implies (2)$: This is immediate by the definition of a spiraling lamination.

$(2)\implies(4)$: Suppose $\Lambda_\Theta$ contains a closed leaf $c$. By construction, $c$ is covered by a line $\alpha$ arising as the intersection $\widehat{\Theta}\cap P_\ell$, where $P_\ell$ is a leaf of $\wt\Lambda_2$, and $\alpha$ is invariant under the action of some nontrivial element $g\in \pi_1(Z_f)$.

If $g$ is contained in $\pi_1(\Gamma)$, then $y(z) = y(g\cdot z)$ for any point $z$ in $\alpha$. Here we continue to use the $xy$-coordinate on $P_\ell$. After flowing $\alpha$ forward along $\wt{\phi}$ inside $P_\ell$ to some level $y = n$, we see that there is a closed leaf in $\Lambda(f)$. But this is impossible by \cite[Lemma 2.1]{JPLimitTree}, so $g$ cannot be contained in $\pi_1(\Gamma)$. Therefore, for any point $z\in\alpha$, $y(z)-y(g\cdot z)$ is a non-zero integer. The metric on $P_\ell$ is such that the length of $\partial_x$ is increasing exponentially with $y$. Periodicity then implies that $\alpha$ has one vertical end and one horizontal end, which is exactly the case considered in \Cref{lem:periodic-line}. In particular, the closed leaf $c$ is homotopic to a closed orbit $\omega$ of $\phi$, which is the quotient of an asymptotic ray of $\alpha$ by its stabilizer (containing $g$). In particular, we have $\langle[\Theta],[\omega]\rangle = 0$. On the other hand, by transversality, $[\Theta]$ pairs non-negatively with all the closed orbits of $\phi$. By \Cref{lem:Fried-cone}, this implies $[\Theta]\in\partial\mathcal{C}$.

$(4)\implies(1)$: This follows directly from \Cref{lem:Fried-cone}. Indeed, if $\Theta$ is a cross section, then $[\Theta]$ pairs positively with all the closed orbits of $\phi$, hence contained in the open cone $\mathcal{C}$.

\end{proof}

\section{Examples}\label{sec:examples}

In this section, we study the ``running example" in \cite{DKL2}, construct non-section transverse graphs and analyze the induced laminations. We refer the reader to \cite{DKL2} for a detailed analysis of the example.

\medskip

\begin{figure}[h!]
    \centering
    \includegraphics[width=0.5\linewidth]{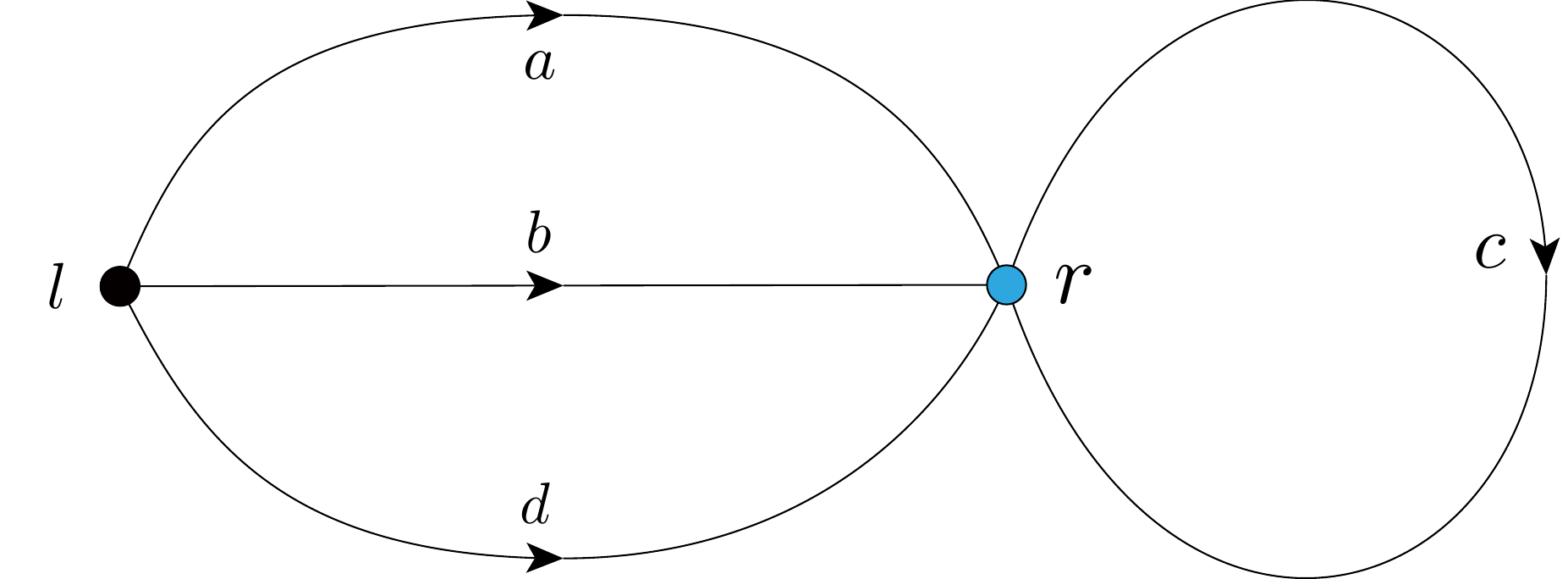}
    \caption{The graph $\Gamma$ in the running example of \cite{DKL2}. The vertex $l$ is in black and the vertex $r$ is in blue.}
    \label{fig:Gamma}
\end{figure}

\begin{figure}[h!]
    \centering
    \includegraphics[width=\linewidth]{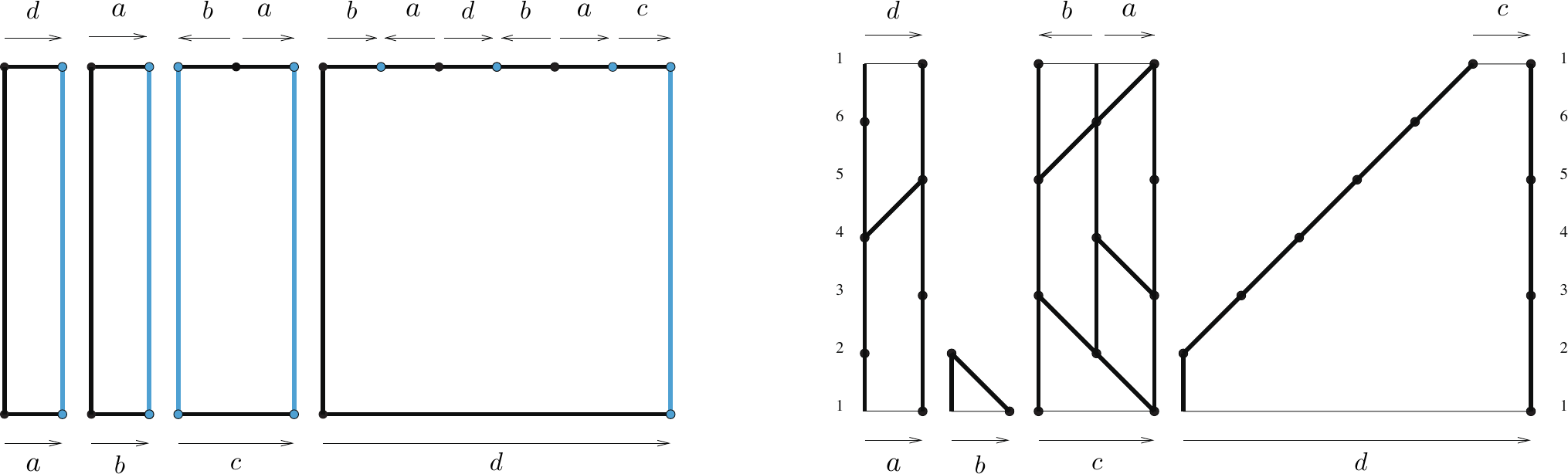}
    \caption{The mapping torus $Z_f$ (left) and the folded mapping torus $X_f$ (right).}
    \label{fig:mapping-torus}
\end{figure}

Let $\Gamma$ be the graph shown in \Cref{fig:Gamma}, with two vertices $l$ and $r$, and $4$ oriented edges $a,b,c$ and $d$. The graph map $f:\Gamma\to\Gamma$ is given by $f(a) = d, f(b) = a, f(c) = b^{-1}a$ and $f(d) = ba^{-1}db^{-1}ac$. This is an expanding irreducible train track map. The mapping torus $Z_f$ and the folded mapping torus $X_f$ with their cell structures are shown in \Cref{fig:mapping-torus}. Note how $X_f$ is obtained from $Z_f$ by folding the rectangles halfway.

The cell structure of $Z_f$ contains $2$ vertices, $6$ edges and $4$ rectangular 2-cells. The vertical edge containing $l$, denoted by $q_l$, is colored black, and the vertical edge containing $r$, denoted by $q_r$, is colored blue.

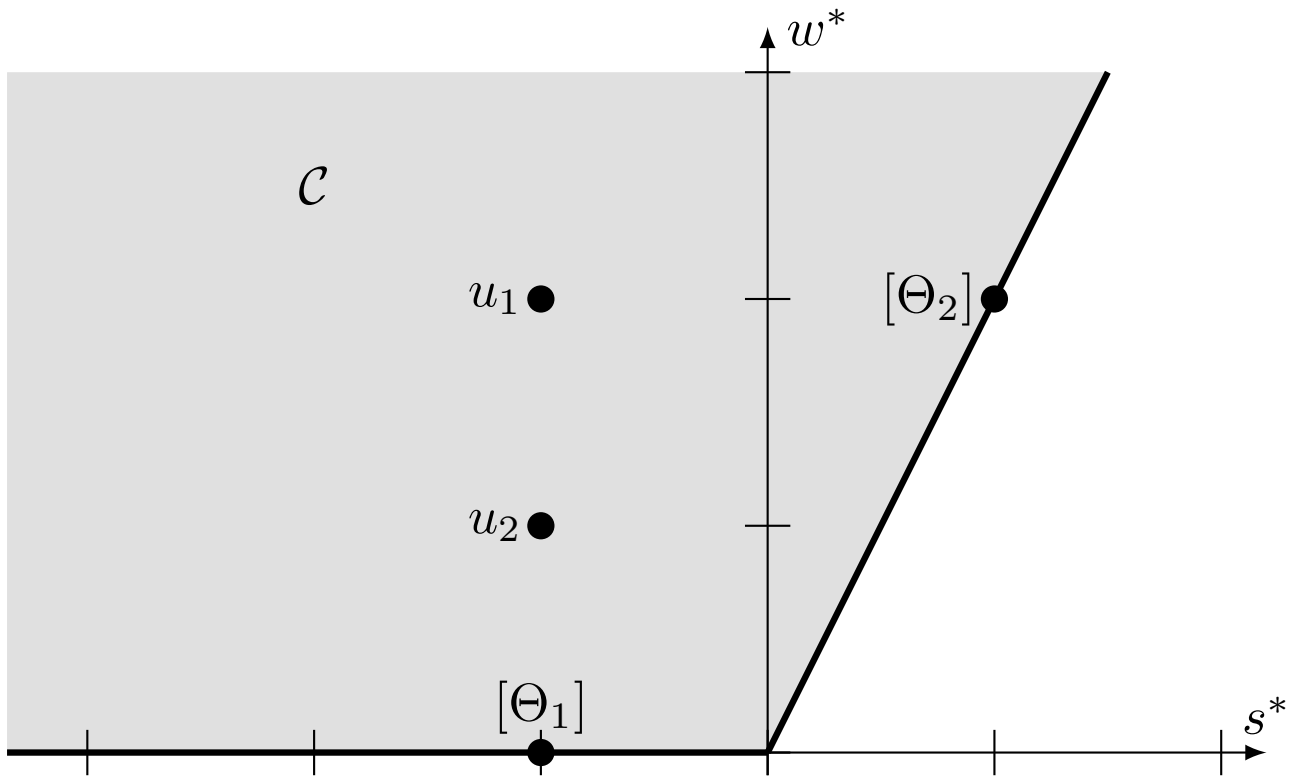
\begin{figure}
\begin{center}
\begin{tikzpicture}[scale = 1.5]
\fill[black!12!white]
(0,0) -- (1.5,3) -- (-3.354,3) -- (-3.354,0) -- (0,0);

\draw[thin, ->] (-2,0) -- (2.2,0) node[above] {$s^*$};
\draw[thin, ->] (0,-.1) -- (0,3.2) node[right] {$w^*$} ;
\foreach \i in {-3,...,2}
{ \draw[thin] (\i,-.1) -- (\i,.1);}
\foreach \i in {0,...,3}
{ \draw[thin] (-.1,\i) -- (.1,\i);}
\draw[very thick] (0,0) -- (1.5,3);
\draw[very thick] (0,0) -- (-3.354,0);

\fill (-1,2) circle (.06cm) node [left] {$u_1$};
\fill (-1,1) circle (.06cm) node [left] {$u_2$};
\fill (-1,0) circle (.06cm) node [above] {$[\Theta_1]$};
\fill (1,2) circle (.06cm) node [left] {$[\Theta_2]$};
\node (S) at (-2,2.5) {$\mathcal{C}$};

\end{tikzpicture}
\caption{The cone of section $\mathcal{C}$.}
\label{fig:Acone-Scone}
\end{center}
\end{figure}

The cell structure of the folded mapping torus has six vertices and no horizontal edges. The vertices are labeled from $v_1$ to $v_6$ according to their height. Between any two distinct vertices $v_i$ and $v_j$ there is at most one edge, and if such an edge exists, we use $[v_i,v_j]$ to denote the oriented edge from $v_i$ to $v_j$. This indicates how the cells are glued together in \Cref{fig:mapping-torus}. The homology $H_1(X_f;\BR)$ is two dimensional, and a basis can be written as $1$-cycles:
\begin{equation*}
    s = \big[[v_1,v_3]-[v_2,v_3]-[v_1,v_2]\big],\,\,\,
    w = \big[[v_1,v_3]+[v_3,v_5]+[v_5,v_1]\big].
\end{equation*}
Let $s^*$ and $w^*$ be the dual basis of $H^1(X_f;\BR)$. Then the cone of section $\mathcal{C}$ is the open cone bounded by the rays $\BR^+\cdot (-s^*)$ and $\BR^+\cdot (s^*+2w^*)$. This cone is canonical associated to the spitting of $\pi_1(G)$ as a semi-direct product $\pi_1(\Gamma)\rtimes\BZ$, and can be viewed as a cone in $H^1(G;\BR)$. See \Cref{fig:Acone-Scone}.

\medskip

We now explain our method to construct a non-section transverse embedded graph. By \Cref{thm:main}, such a graph represents a class in $\partial\mathcal{C}$.

In \cite{DKL2}, the authors construct two cross sections in $X_f$ representing two linearly independent classes $u_1$ and $u_2$ in $\mathcal{C}\subset H^1(Z_f;\BR)$. By taking linear combination of their corresponding cocycles, one can represent a class in $\partial\mathcal{C}$ by an integral cocycle. The corresponding embedded graph in $Z_f$ can be obtained by first adding vertices on edges of $Z_f$ and connecting the dots. This graph is locally separating but not transverse to the semi-flow, since one of the coefficients of $u_1$ and $u_2$ must be negative. However, in some cases one can adjust it to be transverse by pulling it across vertices of $Z_f$ while keeping the graph locally separating. In this way, we can get a transverse graph in $Z_f$ representing a class in $\partial\mathcal{C}$, and its pre-image under the map $\Pi:Z_f\to X_f$ is a corresponding transverse graph in $Z_f$. To simplify our analysis, we also arrange the transverse graphs to be disjoint from vertices of $Z_f$ or $X_f$. There are two classes up to scaling on $\partial\mathcal{C}$, and we use the above approach to obtain transverse representatives of both classes.

\medskip

\begin{figure}[h!]
    \centering
    \includegraphics[width=\linewidth]{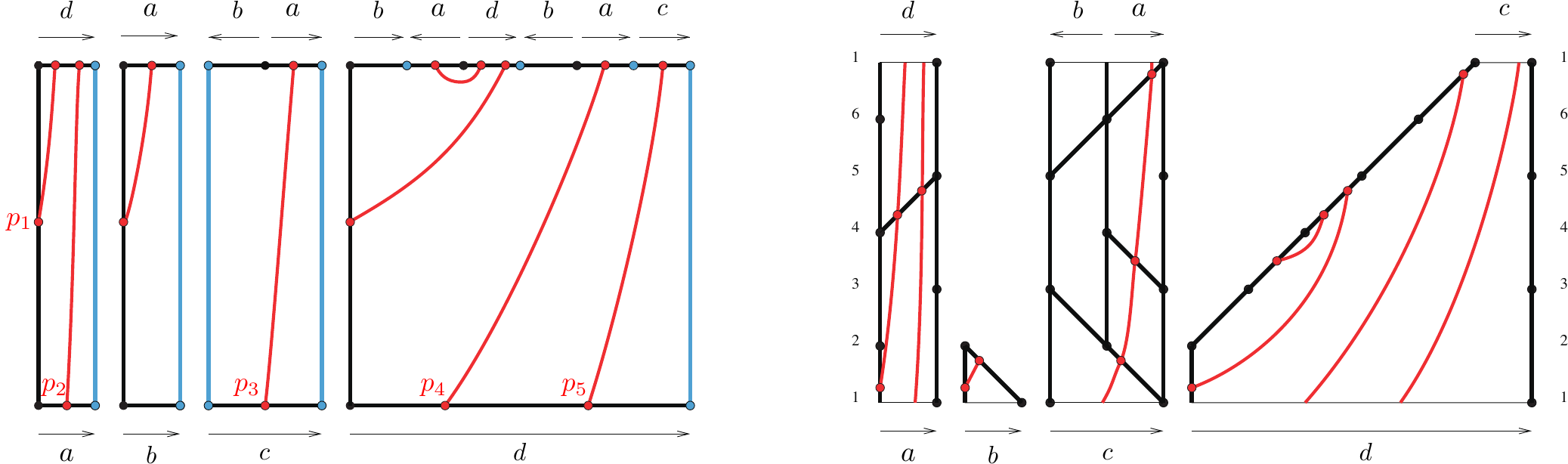}
    \caption{The transverse graphs $\overline{\Theta}_1\subseteq X_f$ (right) and its pre-image $\Theta_1\subset Z_f$ (left) representing the class $-s^*$.}
    \label{fig:Theta-1}
\end{figure}

For the class $-s^*$, a corresponding transverse graph $\overline\Theta_1$ in $X_f$ and its pre-image $\Theta_1$ in $Z_f$ are shown in \Cref{fig:Theta-1}. The graph $\Theta_1$ has five vertices and we label them using $p_i$, $i = 1,\dots,5$. Note that $\Theta_1$ is not $\pi_1$-injective: there is a loop with vertices $\{p_1,p_2,p_4\}$ that is contractible. The same trivial loop survives in $\overline{\Theta}_1$, so $\overline{\Theta}_1$ is not $\pi_1$-injective in $X_f$ either.

\begin{figure}[h!]
    \centering
    \includegraphics[width=0.3\linewidth]{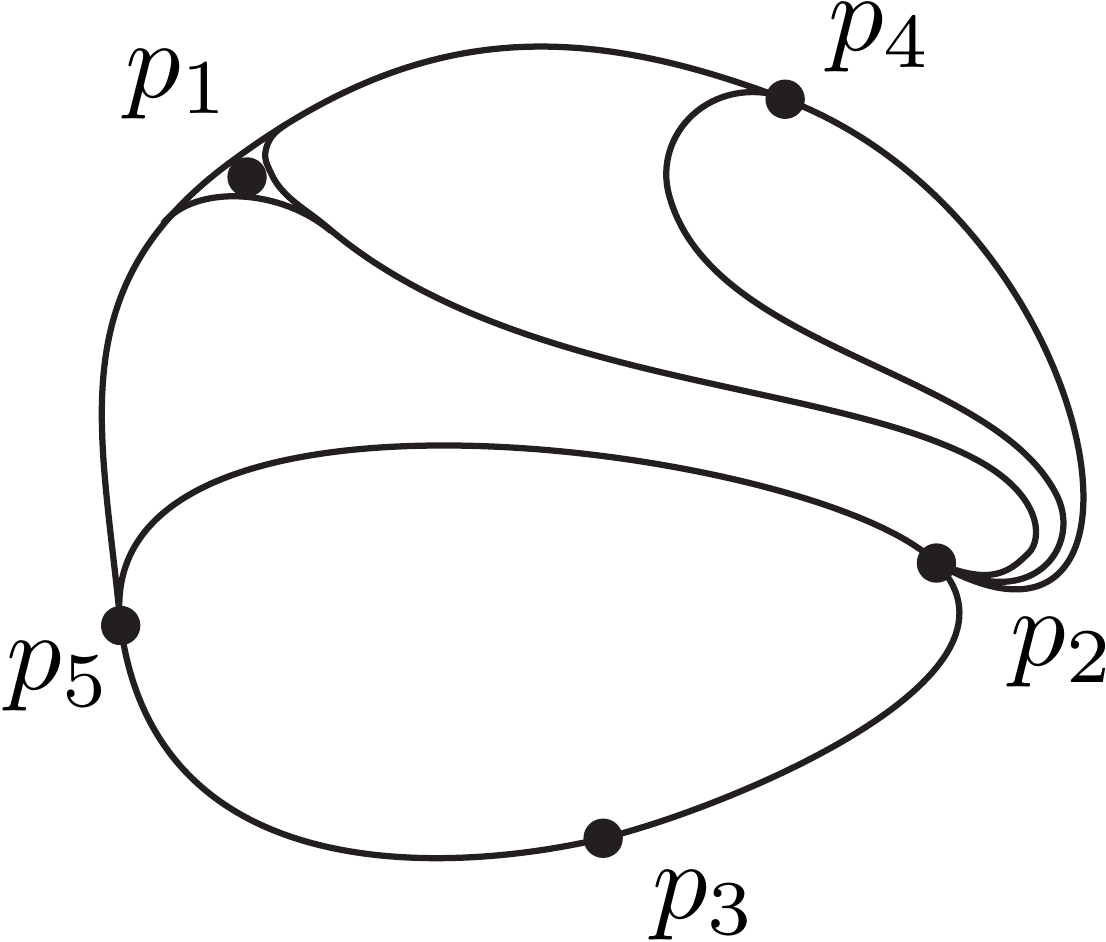}
    \caption{The train track for $\Lambda_{\Theta_1}$ on $\Theta_1$.}
    \label{fig:train-track-1}
\end{figure}

To see what the induced lamination $\Lambda_{\Theta_1}$ is on $\Theta_1$, we identify all the taken turns by leaves of $\Lambda_{\Theta_1}$. Let $v$ be a vertex of $\Theta_1$. If $v$ is on a horizontal edge $e$ of $Z_f$, the only taken turns at $v$ are the ones that contain exactly one edge above $e$ and one edge below $e$. If $v$ is on a vertical edge $e$ of $Z_f$, suppose $e$ is the forward orbit of a vertex $k$ of the graph $\Gamma$. Then the turns at $v$ taken by $\Lambda_{\Theta_1}$ are exactly the ``suspension" of turns at $k$ taken by $\Lambda(f)$. In this case, $\Theta_1$ only intersects one vertical edge $q_l$ in the vertex $p_1$, and all three turns at $l$ is taken under the map $f$. This implies all three turns of $\Theta_1$ at the vertex $p_1$ are taken by $\Lambda_{\Theta_1}$. See \Cref{fig:train-track-1} for the train track structures on vertices of $\Theta_1$ indicating the taken turns. Note that all train routes on $\Theta_1$ intersects vertical edges on $Z_f$ at most once, so all train routes are in fact leaves of $\Lambda_{\Theta_1}$. We see that $\Lambda_{\Theta_1}$ is a spiraling train track with a unique closed leaf $p_2-p_5-p_3$, which is homotopic in $Z_f$ to the third power of the closed orbits formed by the vertical edge $q_r$.

\begin{figure}[h!]
    \centering
    \includegraphics[width=\linewidth]{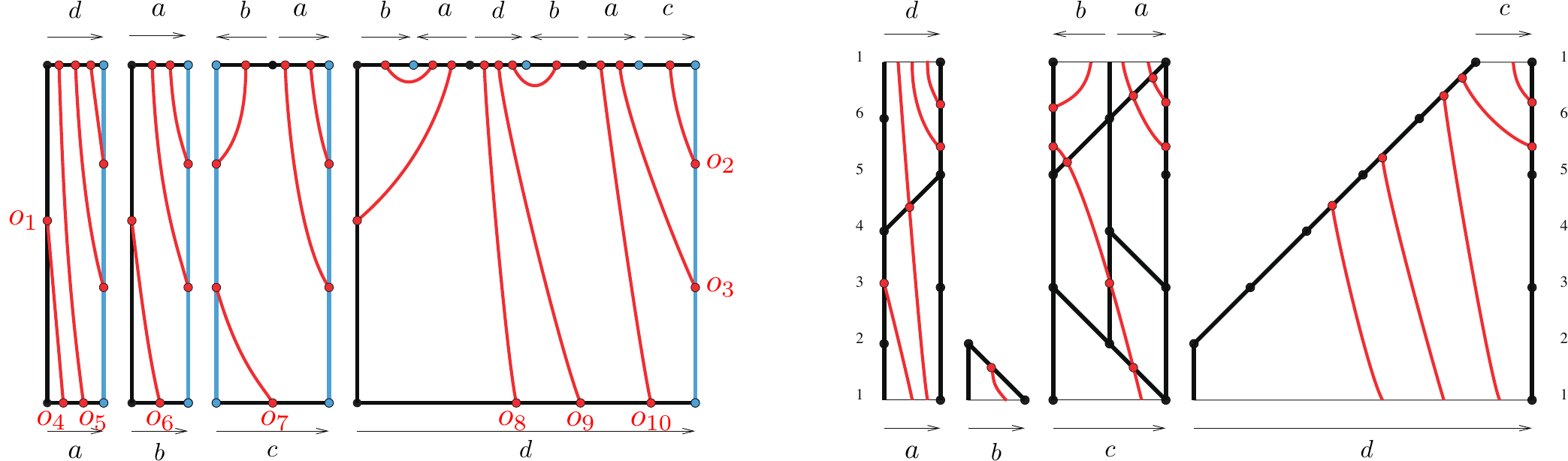}
    \caption{The transverse graphs $\overline{\Theta}_2\subseteq X_f$ (left) and its pre-image $\Theta_2\subset Z_f$ (right) representing the class $s^* + 2w^*$.}
    \label{fig:Theta-2}
\end{figure}

For the class $s^* + 2w^*$, a transverse representative $\overline{\Theta}_2\subseteq X_f$ and its pre-image $\Theta_2\subseteq Z_f$ are shown in \Cref{fig:Theta-2}.

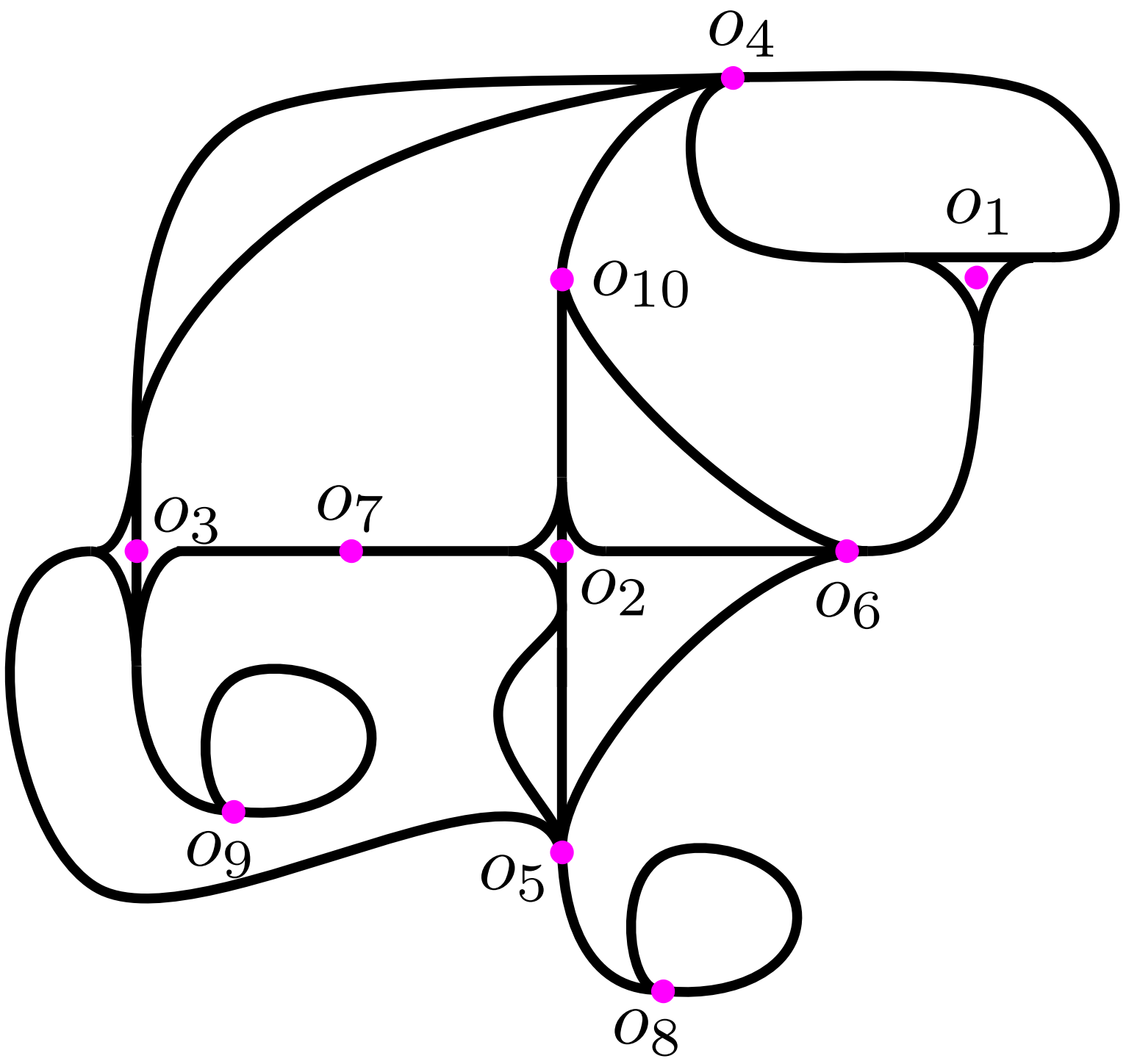
\begin{figure}[h!]
  \centering
  \begin{tikzpicture}
    \node[anchor=south west, inner sep=0] (img) at (0,0) {
      \includegraphics[width=0.7\linewidth]{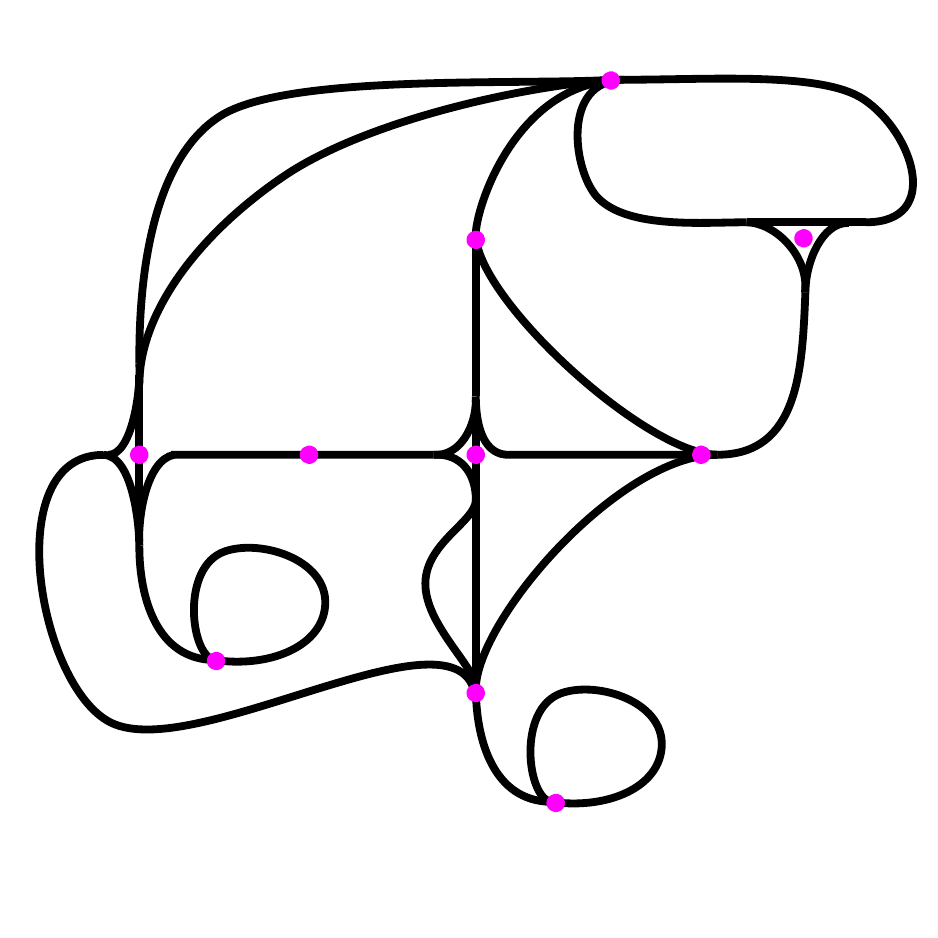}
    };

    \begin{scope}[x={(img.south east)}, y={(img.north west)}]
      

      
      \node[anchor=south] at (0.86, 0.77) {\scalebox{2}{$o_1$}};
      \node[anchor=west] at (0.51, 0.48) {\scalebox{2}{$o_2$}};
      \node[anchor=south west] at (0.15, 0.51) {\scalebox{2}{$o_3$}};
      \node[anchor=south] at (0.66, 0.92) {\scalebox{2}{$o_4$}};
      \node[anchor=north east] at (0.51, 0.27) {\scalebox{2}{$o_5$}};
      \node[anchor=north] at (0.75, 0.5) {\scalebox{2}{$o_6$}};
      \node[anchor=south] at (0.33, 0.52) {\scalebox{2}{$o_7$}};
      \node[anchor=north] at (0.58, 0.14) {\scalebox{2}{$o_8$}};
      \node[anchor=north] at (0.22, 0.29) {\scalebox{2}{$o_9$}};
      \node[anchor=west] at (0.52, 0.74) {\scalebox{2}{$o_{10}$}};
    \end{scope}
  \end{tikzpicture}
  \caption{The train track for $\Lambda_{\Theta_2}$ for $\Theta_2$.}
  \label{fig:train-track-2}
\end{figure}

In this case, $\Theta_2$ has $10$ vertices, and we label them as $o_i$, $i = 1,\dots,10$. One can still use the same method to determine all the turns in $\Theta_2$ taken by the induced lamination $\Lambda_{\Theta_2}$, but not all train routes are leaves of $\Lambda_{\Theta_2}$ in this case. The train track of $\Lambda_{\Theta_2}$ for $\Theta_2$ is shown in \Cref{fig:train-track-2}. There are tree closed leaves in $\Lambda_{\Theta_2}$: the two single-edge loops formed by the edges $[o_8,o_8]$ and $[o_9,o_9]$ respectively,  and the loop formed by the two edges connecting $o_1$ and $o_4$. All of them are homotopic to the unique closed orbits in $Z_f$ that only intersects one edge $d$.
\newpage

\bibliographystyle{alpha}
\bibliography{main}

\end{document}